\documentclass{article}

\usepackage[utf8]{inputenc}
\usepackage{amsmath,amsfonts,amssymb,amsthm,mathtools}
\usepackage{hyperref}

\newtheorem{theorem}{Theorem}
\newtheorem{lemma}{Lemma}
\newtheorem{corollary}{Corollary}
\newtheorem{observation}{Observation}
\newtheorem{remark}{Remark}
\newtheorem{example}{Example}

\newtheorem{proposition}{Proposition}
\newtheorem{construction}{Construction}

\begin{document}

\title{Representing numbers as sums and products of continued fractions with special partial quotients}

\author{Richard Skarka, Ond\v{r}ej Turek
\medskip \\
\normalsize{Department of Mathematics, Faculty of Science, University of Ostrava} \\[-2pt]
\normalsize{701~03 Ostrava, Czechia} \\[4pt]
\normalsize{email: \texttt{richard.skarka.s01@osu.cz}, \texttt{ondrej.turek@osu.cz}}
}

\maketitle

\begin{abstract}
This work is devoted to representing real numbers as sums and products of continued fractions whose partial quotients at odd and even positions are subject to special restrictions. The main result states that any real number can be written as a~sum of two continued fractions whose odd-order partial quotients are all from the set $\{1,2\}$. We also show that any real number with the fractional part $\{x\}\geq\sqrt{5}/2-1$ can be written as a~sum of three continued fractions whose odd-order partial quotients are all equal to $1$. A slightly weaker result is obtained for numbers having the fractional part $\{x\}<\sqrt{5}/2-1$. Finally, we demonstrate that any positive real number can be written as a~product of two continued fractions whose odd-order partial quotients, except for the first one, are all equal to $1$.
\end{abstract}

\vspace{20pt}

\section{Introduction}

A \emph{simple continued fraction} is a~representation of a~real number~$A$ in the~form
$$
A=a_0+\cfrac{1}{a_1+\cfrac{1}{a_2+\cfrac{1}{a_3+\cfrac{1}{\cdots}}}}
$$
with $a_0\in\mathbb{Z}$ and $a_i\in\mathbb{N}$ (for every $i\in\mathbb{N}$) called the~\emph{partial quotients}.

In the~rest of this paper we call a~simple continued fraction only \emph{continued fraction} and use the notation
\begin{equation}\label{continued fraction}
A=[a_0;a_1,a_2,a_3,\ldots]\text{.}
\end{equation}
Every continued fraction~$A$ may be seen as a~sequence~$(a_i)_{i}$. If the sequence~$(a_i)_i$ has finitely many terms, the~continued fraction is called \emph{finite}; otherwise it is called \emph{infinite}. A~continued fraction~\eqref{continued fraction} is infinite if and only if the value~$A$ is irrational.

It is well known that the boundedness of the sequence~$(a_i)_{i}$ is closely related to the approximability of~$A$ by rational numbers. Continued fractions with bounded partial quotients are frequently examined in current literature, see e.g.~\cite{BS2023,G2023,ABH2024,AM2024,CT2024,F2025}. The results have also implications to physics, see e.g.~\cite{ET2017,W2023}.

In this paper we focus on the representability of real numbers as sums and products of continued fractions with bounded odd-order partial quotients. While various results were already formulated on representations where all the partial quotients satisfy the same restrictions, see e.g.~\cite{H1947,C1971,D1973,H1975}, continued fractions with different restrictions on odd-order and even-order partial quotients attracted the attention only recently. In particular, it was shown~\cite{HT2023} that every $x\in\mathbb{R}$ can be represented as a~sum
\begin{equation}\label{soucet}
x=[a_0;a_1,1,a_3,1,\ldots]+[b_0;b_1,1,b_3,1,\ldots]
\end{equation}
and every $x>0$ is representable as a~product 
\begin{equation}\label{soucin}
x=[a_0;a_1,1,a_3,1,\ldots]\cdot[b_0;b_1,1,b_3,1,\ldots].
\end{equation}
Independently of this result, continued fractions of type $[0;a_1,1,a_3,1,a_5,1,\ldots]$ were recently applied in~graph theory as a tool for the study of possible numbers of spanning trees~\cite{CKP2024}.

In view of the established representations~\eqref{soucet} and~\eqref{soucin}, a natural question arises how the~situation changes when we restrict odd-order partial quotients to be $1$, instead of even-order partial quotients. This problem has been studied in~\cite{Tang} where it was proved~\cite[Thm.\,1.1]{Tang} that every $x\in\mathbb{R}$ with fractional part $\{x\}\geq1/2$ can be represented as a~sum
\begin{equation}\label{soucettang}
x=[a_0;1,a_2,1,a_4,\ldots]+[b_0;1,b_2,1,b_4,\ldots]
\end{equation}
and~\cite[Thm.\,1.2]{Tang} that every $x>0$ with $\{x\}\geq1/2$ is representable as a~product 
\begin{equation}\label{soucintang}
x=[a_0;1,a_2,1,a_4,\ldots]\cdot[b_0;1,b_2,1,b_4,\ldots].
\end{equation}
Generalizations of those results will be discussed in this paper.

We will also study sums and products of two continued fractions such that one of the continued fractions has the odd-order partial quotients equal to $1$ while the other continued fraction is subject to a restriction on its even-order partial quotients.

\section{Preliminaries}

Every irrational number can be written as a~unique continued fraction. Every rational number can be written as a~continued fraction in two ways: either with the last partial quotient being equal to $1$ or with the last partial quotient being greater than $1$.

The reciprocal of every $A>1$ given by~\eqref{continued fraction} has the continued fraction representation
$$
\frac{1}{A}=\frac{1}{[a_0;a_1,a_2,a_3,\ldots]}=[0;a_0,a_1,a_2,a_3,\ldots]\text{.}
$$
If $0<A<1$, we have $a_0=0$; then
$$
\frac{1}{A}=\frac{1}{[0;a_1,a_2,a_3,\ldots]}=[a_1;a_2,a_3,\ldots]\text{.}
$$
Let $A=[a_0;a_1,a_2,\ldots,a_k,\ldots]$ be a~continued fraction. Then the~finite continued fraction
$$
A_k=[a_0;a_1,a_2,\ldots,a_k]=\frac{p_k}{q_k}\,,
$$
is called the~\emph{$k$-th convergent} of the continued fraction~$A$. The notation $A_k$ for the $k$-th convergent of $A$ will be frequently used in this paper. Note that~\cite[p.~4]{K1964}
\begin{equation}\label{jmerz}
q_k=a_kq_{k-1}+q_{k-2}
\end{equation}
for every $k\geq2$.

The convergents of a~given $A\in\mathbb{R}$ form a~sequence~$(A_k)_{k}$. This sequence always converges~\cite[p.~8]{K1964} and its limit is $A$.

It is well-known~\cite[p.~9]{K1964} that all even convergents are less than or equal to~$A$ and all odd convergents are greater than or equal to~$A$. Note that the~sequence of all even convergents is increasing and the~sequence of all odd convergents is decreasing~\cite[p.~6]{K1964}.

We will use following identities from~\cite[p.~6]{K1964}. Let $k\geq1$. Then it yields that
\begin{equation}\label{dif1}
\frac{p_{k-1}}{q_{k-1}}-\frac{p_k}{q_k}=\frac{(-1)^k}{q_kq_{k-1}}\text{,}
\end{equation}
\begin{equation}\label{pomer}
\frac{q_k}{q_{k-1}}=[a_k;a_{k-1},\ldots,a_1]\text{.}
\end{equation}
Let $k\geq2$. Then it yields that
\begin{equation}\label{dif2}
\frac{p_{k-2}}{q_{k-2}}-\frac{p_k}{q_k}=\frac{(-1)^{k-1}a_k}{q_kq_{k-2}}\text{.}
\end{equation}

\section{Results}

We start with an observation on the representability of numbers in the form~\eqref{soucettang}.

\begin{observation}\label{obs}
There are numbers $x\in\mathbb{R}$ which are not representable as a~sum
\begin{equation}\label{sumll}
x=[a_0;1,a_2,1,\ldots]+[b_0;1,b_2,1,\ldots]
\end{equation}
with $a_{2n-1}=b_{2n-1}=1$ for each $n\in\mathbb{N}$.
\end{observation}

\begin{proof}
We know that
$$
[a_0;1,a_2,1,a_4,\ldots]\geq[a_0;1,1,1,1,\ldots]=a_0+\varphi-1\text{,}
$$
where $\varphi=\frac{1+\sqrt{5}}{2}=[1;\overline{1}]$ denotes the~golden ratio, and
$$
[a_0;1,a_2,1,a_4,\ldots]<[a_0;1]=a_0+1\text{.}
$$
Thus, for arbitrary even-order partial quotients one always gets
$$
[a_0;1,a_2,1,\ldots]\in[a_0+\varphi-1,a_0+1)\text{,}
$$
$$
[b_0;1,b_2,1,\ldots]\in[b_0+\varphi-1,b_0+1)\text{.}
$$
Hence,
\begin{equation*}
x\in[a_0+b_0+2\varphi-2,a_0+b_0+2)
=[a_0+b_0+1+(2\varphi-3),a_0+b_0+2)\text{,}
\end{equation*}
where $2\varphi-3=\sqrt{5}-2\approx0.236\cdots\in[0,1)$, so $\{x\}\in[\sqrt{5}-2,1)$.

Therefore, no number $x\in\mathbb{R}$ such that $\{x\}<\sqrt{5}-2$ can be expressed as the~mentioned sum.
\end{proof}

\begin{theorem}\label{th1}
All numbers $x\in\mathbb{R}$ are representable as a~sum
$$
x=[a_0;a_1,a_2,a_3,a_4,\ldots]+[0;b_1,b_2,b_3,b_4,\ldots]
$$
with $a_0=\lfloor x\rfloor-1$ and $a_{2n-1},b_{2n-1}\in\{1,2\}$ for every $n\in\mathbb{N}$.
\end{theorem}

\begin{proof}
See Section~4 for the proof.
\end{proof}

\begin{theorem}
Every $x\in\mathbb{R}$ having the fractional part $\{x\} \geq \frac{\sqrt{5}}{2}-1$ can be written as a~sum of three continued fractions with all the odd-order partial quotients equal to $1$. Additionally, every $x\in\mathbb{R}$ is representable as a~sum
$$
x=A+B+C\text{,}
$$
where
$$
A=[0;1,a_2,1,a_4,\ldots]\text{,}
$$
$$
B=[0;1,b_2,1,b_4,\ldots]
$$
with $a_{2n-1}=b_{2n-1}=1$ for every $n\in\mathbb{N}$ and
$$
C=[c_0;c_1,c_2,\overline{1}]
$$
with $c_0=\lfloor x\rfloor-2$, $c_1\in\{1,2\}$ and $c_2\in\mathbb{N}$.
\end{theorem}

\begin{proof}
At first we will demonstrate that it is always possible to set $C$ from the theorem in the way that $x-C\in[3/2,2)$. With this result in hand, one can \cite[Prop.~3.6]{Tang} find a~representation of $x-C$ such that
$$
x-C=[0;1,a_2,1,a_4,\ldots]+[0;1,b_2,1,b_4,\ldots]\text{,}
$$
which gives the sought representation
$$
x=[0;1,a_2,1,a_4,\ldots]+[0;1,b_2,1,b_4,\ldots]+C\text{.}
$$
When constructing $C$, we distinguish $3$ cases depending on the value of $\{x\}$.
\begin{enumerate}
\item[(i)] For $\{x\}<\frac{\sqrt{5}}{2}-1=0.118\cdots$ we set
$$
C=[\lfloor x\rfloor-2;2,\overline{1}]\,;
$$
then a simple manipulation gives
\begin{equation*}
C=\lfloor x\rfloor-2+[0;2,\overline{1}]=\lfloor x\rfloor-2+\frac{1}{2+(\varphi-1)}
=\lfloor x\rfloor-\frac{\sqrt{5}+1}{2}\,.
\end{equation*}
Hence
\begin{equation*}
x-C=x-\bigg(\lfloor x\rfloor-\frac{\sqrt{5}+1}{2}\bigg)=\{x\}+\frac{\sqrt{5}+1}{2}\,.
\end{equation*}
In view of the assumption $\{x\}<\frac{\sqrt{5}}{2}-1$, we get
$$
x-C\in\bigg[\frac{\sqrt{5}+1}{2},\sqrt{5}-\frac{1}{2}\bigg),
$$
and so $x-C\in[3/2,2)$.
\item[(ii)] For $\{x\}\in\big[\frac{\sqrt{5}}{2}-1,\frac{\sqrt{5}-1}{2}\big)$ we set
$$
C=[\lfloor x\rfloor-2;\overline{1}]\,;
$$
then
\begin{equation*}
C=\lfloor x\rfloor-2+[0;\overline{1}]
=\lfloor x\rfloor-2+(\varphi-1)
=\lfloor x\rfloor-2+\frac{\sqrt{5}-1}{2}
\end{equation*}
so
\begin{equation*}
x-C
=\{x\}+2-\frac{\sqrt{5}-1}{2}.
\end{equation*}
Using the assumption $\{x\}\in\big[\frac{\sqrt{5}}{2}-1,\frac{\sqrt{5}-1}{2}\big)$, one again gets
$x-C\in[3/2,2)$.
\item[(iii)] For $\{x\}\geq\frac{\sqrt{5}-1}{2}=0.618\cdots$ we set
$$
C=[\lfloor x\rfloor-2;1,c_2,\overline{1}]\text{,}
$$
where $c_2\in\mathbb{N}$ will be specified later. Then
\begin{equation*}
\begin{split}
x-C&=x-(\lfloor x\rfloor-2+[0;1,c_2,\overline{1}])
=\{x\}+2-[0;1,c_2,\overline{1}]\\
&=\{x\}+2-\frac{\varphi c_2+1}{\varphi(c_2+1)+1}
=\{x\}+1+\frac{\varphi}{\varphi(c_2+1)+1}\text{.}
\end{split}
\end{equation*}
Because $\{x\}\geq\frac{\sqrt{5}-1}{2}=\frac{1}{\varphi}$ and one can easily verify that
$$
0<\frac{\varphi}{\varphi(c_2+1)+1}\leq\frac{\varphi}{2\varphi+1}=2-\varphi\text{,}
$$
we have
\begin{equation*}
x-C=\{x\}+1+\frac{\varphi}{\varphi(c_2+1)+1}
>\frac{1}{\varphi}+1+0=\varphi\geq3/2\text{.}
\end{equation*}
To ensure that $x-C<2$, we shall set the value of $c_2$ to satisfy
$$
\{x\}+1+\frac{\varphi}{\varphi(c_2+1)+1}<2\text{,}
$$
which is always possible to do due to $\{x\}+1<2$ and
$$
\lim_{c_2\to\infty}\bigg(\frac{\varphi}{\varphi(c_2+1)+1}\bigg)=0\text{.}
$$ 
\end{enumerate}
To sum up, in all cases we get that $x-C\in[3/2,2)$. In particular, the choice of $C$ in cases (ii) and (iii) guarantees that $c_1=1$, which proves the statement of the theorem for $\{x\}\geq\frac{\sqrt{5}}{2}-1$. The proof is completed.
\end{proof}

\begin{remark}\label{rem}
Can every $x\in\mathbb{R}$ be represented as a~sum
\begin{equation}\label{mixed sum}
x=[a_0;1,a_2,1,a_4,\ldots]+[1;b_1,1,b_3,1,\ldots]\,,
\end{equation}
where the first summand has all \emph{odd-order} partial quotients equal to $1$, while the second summand has \emph{even-order} partial quotients equal to $1$?

Observe that
\begin{equation*}
\{[a_0;1,a_2,1,a_4,\ldots]+[1;b_1,1,b_3,1,\ldots]\} 
\subset\bigcup_{a_0\in\mathbb{Z}}(\varphi+a_0,\varphi+1+a_0)\text{;}
\end{equation*}
hence numbers $x\in\mathbb{R}$ with $\{x\}=\varphi-1$ obviously cannot have both summands infinite. Their decomposition can be constructed as
$$
x=[\lfloor x\rfloor-2;1]+[1;\overline{1}].
$$
Regarding numbers with $\{x\}\neq\varphi-1$, it remains an~open problem whether the representation~\eqref{mixed sum} always exists with both continued fractions being infinite.
\end{remark}

It was already proved~\cite[Thm.\,1.2]{Tang} that every $x>0$ with $\{x\}\geq1/2$ is representable as product~\eqref{soucintang}. Theorem~\ref{thmobs2} below improves this result for any $x\geq1/2$ (having any value of the fractional part $\{x\}$).

\begin{theorem}\label{thmobs2}
Every real number $x\geq1/2$ is representable as a~product
$$
x=[a_0;1,a_2,1,\ldots]\cdot[b_0;1,b_2,1,\ldots]
$$
with $a_{2n-1}=b_{2n-1}=1$ for each $n\in\mathbb{N}$.
\end{theorem}

\begin{proof}
We use the result from~\cite[Thm.\,1.2]{HT2023} which says that every positive number is representable as a~product of two continued fractions with even-order partial quotients being ones. By this result, the~number~$x^{-1}>0$ is representable as
\begin{equation}\label{1/x}
x^{-1}=[c_0;c_1,1,c_3,1,\ldots]\cdot[d_0;d_1,1,d_3,1,\ldots]\text{.}
\end{equation}
Moreover, by the same theorem~\cite[Thm.\,1.2]{HT2023}, $c_0$ and $d_0$ can be chosen as $c_0=\lceil x^{-1}\rceil-1$ and $d_0=1$.

Therefore, for $x\geq1$ (i.e., for $x^{-1}\leq1$) we have $c_0=0$, and so the reciprocal of the product~\eqref{1/x} gives the representation
$$
x=[c_1;1,c_3,1,\ldots]\cdot[0;1,d_1,1,d_3,1,\ldots]\text{.}
$$
For $1/2\leq x<1$ (i.e., for $1<x^{-1}\leq2$) we have $c_0=1$, and so the reciprocal of the product~\eqref{1/x} gives the representation
$$
x=[0;1,c_1,1,c_3,1,\ldots]\cdot[0;1,d_1,1,d_3,1,\ldots]\text{.}
$$
This proves our theorem for each $x\geq1/2$.
\end{proof}

Observation~\ref{Thm4} below shows that Theorem~\ref{thmobs2} can be amended to positive numbers~$x<1/2$ by allowing $a_1\in\mathbb{N}$.

\begin{observation}\label{Thm4}
Every real number~$x\in(0,1)$ is representable as a~product
$$
x=A\cdot B\text{,}
$$
where
$$
A=[0;a_1,a_2,1,a_4,1,\ldots]\text{,}
$$
$$
B=[0;1,b_2,1,b_4,1,\ldots]
$$
with $a_1=\lceil x^{-1}\rceil-1$ and $a_{2n+1}=b_{2n-1}=1$ for each $n\in\mathbb{N}$.
\end{observation}

\begin{proof}
We again use the result from~\cite[Thm.\,1.2]{HT2023} which guarantees that the~number~$x^{-1}>0$ is representable as
$$
x^{-1}=[c_0;c_1,1,c_3,1,\ldots]\cdot[1;d_1,1,d_3,1,\ldots]\text{,}
$$
where $c_0$ can be chosen as $c_0=\lceil x^{-1}\rceil-1$.

If $x<1$, then $x^{-1}>1$ and $c_0\geq1$. Considering the above representation of $x^{-1}$ and taking its reciprocal, we obtain the representation of $x$ in the form
$$
x=[0;c_0,c_1,1,c_3,1,\ldots]\cdot[0;1,d_1,1,d_3,1,\ldots]
$$
with $c_0=\lceil x^{-1}\rceil-1$.
\end{proof}

\begin{corollary}\label{corprod}
Every real number $x>0$ is representable as a~product
$$
x=A\cdot B\text{,}
$$
where
$$
A=
\begin{cases*}
[a_0;1,a_2,1,a_4,1,\ldots] & \text{for} $x\in[1,\infty)$ \\
[0;a_1,a_2,1,a_4,1,\ldots] & \text{for} $x\in(0,1)$
\end{cases*}
$$
with $a_0\in\mathbb{N}$, $a_1=\lceil x^{-1}\rceil-1$, $a_{2n+1}=1$ for every $n\in\mathbb{N}$, and
$$
B=[0;1,b_2,1,b_4,1,\ldots]
$$
with $b_{2n-1}=1$ for every $n\in\mathbb{N}$.
\end{corollary}

\section{Proof of Theorem~1}

We provide a~constructive proof assuming that $x\in[1,2)$, namely, an~algorithm to get all partial quotients of~$A$ and~$B$.

\begin{construction}\label{constr1}
Assume that $x\in[1,2)$ and set
$$
a_0=\lfloor x\rfloor-1=0\text{,}
$$
$$
b_0=0\text{,}
$$
$$
a_1=1\text{,}
$$
$$
b_1=
\begin{cases*}
1 & \text{for} $x\geq3/2$ \\
2 & \text{for} $x<3/2$\text{.}
\end{cases*}
$$
For every $k\in\mathbb{N}$ with an~initial value $k=1$, we construct the partial quotients $a_{2k},a_{2k+1},b_{2k},b_{2k+1}$ as follows:

\begin{enumerate}
	\item Find an~$i\in\mathbb{N}$, $i\geq2$ such that
	\begin{equation}\label{algorit1}
		\bigg[0;\ldots,a_{2k-1},\frac{i}{2}\bigg]\leq x-B_{2k-1}
		<\bigg[0;\ldots,a_{2k-1},\frac{i+1}{2}\bigg]\text{.}
	\end{equation}
	\item Set $a_{2k}\in\mathbb{N}$, $a_{2k+1}\in\{1,2\}$ such that 
		\begin{equation}\label{algorit3}
		\frac{i+1}{2}=a_{2k}+\frac{1}{a_{2k+1}}\text{.}
		\end{equation}
	\item Find a~$j\in\mathbb{N}$, $j\geq2$ such that
	\begin{equation}\label{algorit2}
		\bigg[0;\ldots,b_{2k-1},\frac{j}{2}\bigg]\leq x-A_{2k+1}
		<\bigg[0;\ldots,b_{2k-1},\frac{j+1}{2}\bigg]\text{.}
	\end{equation}
	\item Set $b_{2k}\in\mathbb{N}$, $b_{2k+1}\in\{1,2\}$ such that
		\begin{equation}\label{algorit4}
		\frac{j+1}{2}=b_{2k}+\frac{1}{b_{2k+1}}\text{.}
		\end{equation}
	\item Set $k:=k+1$ and repeat all steps for the~new value of~$k$.
\end{enumerate}
\end{construction}

By the ``$0$-th step of the algorithm'' we will mean the setting of partial quotients $a_0,b_0,a_1,b_1$ according to Construction~\ref{constr1}. Now, we are supposed to show that:
\begin{itemize}
\item the given algorithm runs successfully for every $k\in\mathbb{N}$, i.e., for every $k\in\mathbb{N}$ there exist $i,j\in\mathbb{N}$, $i,j\geq2$ that allow us to satisfy conditions~\eqref{algorit1}--\eqref{algorit4},
\item a~sum $[0;a_1,a_2,a_3,\ldots]+[0;b_1,b_2,b_3,\ldots]$ with the partial quotients given by the algorithm converges to the given $x\in[1,2)$.
\end{itemize}
The first point will be proved with Remark~\ref{ijremark} and Lemma~\ref{th1obs3}. The second point will be proved with Proposition~\ref{rem2point}.

\begin{remark}
Note that if the~equality is attained either in~\eqref{algorit1} or in~\eqref{algorit2}, we can terminate the algorithm and get a~representation with two finite continued fractions.
\end{remark}

\begin{example}
Assume that $x=1$. Then Construction~\ref{constr1} can be terminated in \eqref{algorit1}, and we get 
$$
1=[0;1,1]+[0;2]\text{.}
$$
Alternatively, we can continue further and get the representation
$$
1=[0;1,\overline{1,2}]+[0;2,\overline{2,1}]\text{.}
$$
\end{example}

\begin{remark}\label{ijremark}
Note that conditions \eqref{algorit3} and \eqref{algorit4} can be satisfied in every step, i.e., for every $k\in\mathbb{N}$, and they return unique $a_{2k},a_{2k+1}$ and $b_{2k},b_{2k+1}$, respectively.
\end{remark}

\begin{observation}\label{th1obs2}
Let $x\in[1,2)$. Both conditions \eqref{algorit1} and \eqref{algorit2} are satisfied in the first step, i.e., for $k=1$.
\end{observation}

\begin{proof}
For $k=1$, there obviously exists an $i$ satisfying \eqref{algorit1} if and only if
$$
\bigg[0;1,\frac{1+1}{2}\bigg]\leq x-[0;b_1]<\lim_{i\to\infty}\bigg[0;1,\frac{i+1}{2}\bigg]\text{,}
$$
that is, if and only if
\begin{equation}\label{first step}
\frac{1}{2}\leq x-\frac{1}{b_1}<1\text{.}
\end{equation}
Now we distinguish 2 cases:
\begin{itemize}
\item If $x\in[3/2,2)$, then Construction~\ref{constr1} gives $b_1=1$, and \eqref{first step} holds true;
\item if $x\in[1,3/2)$, then Construction~\ref{constr1} gives $b_1=2$, and \eqref{first step} holds true as well.
\end{itemize}
To sum up, for any $x\in[1,2)$ there is an $i\in\mathbb{N}$, $i\geq2$ obeying \eqref{algorit1}.

Before proceeding to inequality~\eqref{algorit2}, note that step (2.) of Construction~\ref{constr1} gives
$$
\bigg[0;1,\frac{i+1}{2}\bigg]=\bigg[0;1,a_2+\frac{1}{a_3}\bigg]=[0;1,a_2,a_3]=A_3\,;
$$
plugging this result into \eqref{algorit1}, we get
\begin{equation}\label{1stcb1}
	\bigg[0;1,\frac{i}{2}\bigg] \leq x-\frac{1}{b_1}<A_3\text{.}
\end{equation}

For $k=1$, there exists a $j$ satisfying \eqref{algorit2} if and only if
$$
\bigg[0;b_1,\frac{1+1}{2}\bigg]\leq x-A_3<\lim_{j\to\infty}\bigg[0;b_1,\frac{j+1}{2}\bigg]\text{,}
$$
that is, iff
$$
\frac{1}{b_1+1}\leq x-A_3<\frac{1}{b_1}\text{.}
$$
The inequality $x-A_3<1/b_1$ holds true by virtue of \eqref{1stcb1}, so it suffices to verify
\begin{equation}\label{first step 2}
\frac{1}{b_1+1}\leq x-A_3\text{.}
\end{equation}
We again distinguish two cases.
\begin{itemize}
\item If $x\in[3/2,2)$, we have $b_1=1$, and inequality~\eqref{first step 2} takes the form $1/2 \leq x-A_3$. This is obviously true due to $x\geq3/2$ and $A_3=[0;1,a_2,a_3]<1$.

\item If $x\in[1,3/2)$, we have $b_1=2$, and inequality~\eqref{first step 2} takes the form $1/3 \leq x-A_3$. To prove its validity, we use \eqref{1stcb1} and $i\geq2$ as follows:
\begin{equation*}
\begin{split}
x-A_3 &= x - \bigg[0;1,\frac{i+1}{2}\bigg] 
= \left(x - \bigg[0;1,\frac{i}{2}\bigg]\right) - \left(\bigg[0;1,\frac{i+1}{2}\bigg] - \bigg[0;1,\frac{i}{2}\bigg]\right) \\
&\geq \frac{1}{b_1} - \frac{2}{i^2+5i+6} \geq \frac{1}{2} - \frac{2}{2^2+5\cdot2+6} 
= \frac{2}{5} \geq \frac{1}{3}\,.
\end{split}
\end{equation*}
\end{itemize}
Consequently, for each $x\in[1,2)$, there is a $j$ that satisfies condition \eqref{algorit2} for $k=1$.
\end{proof}

\begin{observation}\label{th1obs1}
Let $x\in[1,2)$ and $k\in\mathbb{N}$. Assume that Construction~\ref{constr1} runs successfully up to $(k-1)$th step. Then there exists $i\in\mathbb{N}$, $i\geq2$ satisfying~\eqref{algorit1} in the $k$-th step if and only if
\begin{equation}\label{th1alt1}
[0;a_1,\ldots,a_{2k-1},1]\leq x-B_{2k-1}\text{.}
\end{equation}
Assume that Construction~\ref{constr1} runs successfully up to $(k-1)$th step and that \eqref{algorit1} is satisfied in the $k$-th step. Then there exists $j\in\mathbb{N}$, $j\geq2$ satisfying~\eqref{algorit2} in the $k$-th step if and only if
\begin{equation}\label{th1alt2}
[0;b_1,\ldots,b_{2k-1},1]\leq x-A_{2k+1}\text{.}
\end{equation}
\end{observation}

\begin{proof}
There exists some $i\in\mathbb{N}$, $i\geq2$ satisfying~\eqref{algorit1} if and only if
\begin{equation*}
\bigg[0;a_1,\ldots,a_{2k-1},\frac{2}{2}\bigg]\leq x-B_{2k-1}
<\lim_{i\to\infty}\bigg[0;\ldots,a_{2k-1},\frac{i+1}{2}\bigg]\text{,}
\end{equation*}
that is,
\begin{equation}\label{lem1e1}
[0;a_1,\ldots,a_{2k-1},1]\leq x-B_{2k-1}<A_{2k-1}\text{.}
\end{equation}
By assumption, inequality \eqref{algorit2} is satisfied for some~$j$ in the $(k-1)$th step, i.e.,
\begin{equation*}
	\begin{split}
		x-A_{2(k-1)+1}&=x-A_{2k-1}
		< \bigg[0;...,b_{2(k-1)-1},\underbrace{\frac{j+1}{2}}_{b_{2(k-1)}+\frac{1}{b_{2(k-1)+1}}}\bigg]\\
		&= [0;...,b_{2k-3},b_{2k-2},b_{2k-1}] = B_{2k-1}\text{.}
	\end{split}
\end{equation*}
Consequently, the second inequality in~\eqref{lem1e1} is always satisfied under assumptions of Observation~\ref{th1obs1}, and so \eqref{lem1e1} is equivalent to \eqref{th1alt1}.

Also, there exists some $j\in\mathbb{N}$, $j\geq2$ satisfying~\eqref{algorit2} if and only if
\begin{equation*}
\bigg[0;b_1,\ldots,b_{2k-1},\frac{2}{2}\bigg]\leq x-A_{2k+1}
<\lim_{j\to\infty}\bigg[0;\ldots,b_{2k-1},\frac{j+1}{2}\bigg]\text{,}
\end{equation*}
that is,
\begin{equation}\label{lem1e2}
[0;b_1,\ldots,b_{2k-1},1]\leq x-A_{2k+1}<B_{2k-1}\text{.}
\end{equation}
Since we assume that inequality \eqref{algorit1} is satisfied for some~$i$ in the $k$-th step, i.e.,
\begin{equation*}
		x-B_{2k-1}< \bigg[0;...,a_{2k-1},\underbrace{\frac{i+1}{2}}_{a_{2k}+\frac{1}{a_{2k+1}}}\bigg]
		= [0;...,a_{2k-1},a_{2k},a_{2k+1}] = A_{2k+1}\text{,}
\end{equation*}
the second inequality in~\eqref{lem1e2} is always satisfied, and so \eqref{lem1e2} is equivalent to \eqref{th1alt2}.
\end{proof}

Lemma~\ref{helplemA} below is a technical result concerning the case when~\eqref{algorit1} cannot be satisfied in the $(k+1)$th step. It will be used later (Lemma~\ref{th1obs3}) for proving that the algorithm in Construction~\ref{constr1} runs successfully for every $k\in\mathbb{N}$.

\begin{lemma}\label{helplemA}
Let $x\in[1,2)$, $k\in\mathbb{N}$, and $a_1,b_1,\ldots,a_{2k+1},b_{2k+1}$ be the partial quotients obtained from Construction~\ref{constr1}. If
\begin{equation}\label{th1a2}
x-B_{2k+1}<[0;a_1,\ldots,a_{2k+1},1]\text{,}
\end{equation}
then $a_{2k+1}=2$. Furthermore, if $b_{2k+1}=2$, then
$$
[2;a_{2k},\ldots,a_2,a_1]>2\cdot[b_{2k};b_{2k-1},\ldots,b_2,b_1]\text{,}
$$
and if $b_{2k+1}=1$, then
$$
[2;a_{2k},\ldots,a_1]>2\cdot[b_{2k};b_{2k-1},\ldots,b_1]+1\text{.}
$$
\end{lemma}

\begin{proof}
By Construction~\ref{constr1}, there are $i,j\in\mathbb{N}$, $i,j\geq2$ such that
\begin{gather}
x-B_{2k-1}\geq\bigg[0;a_1,\ldots,a_{2k-1},\frac{i}{2}\bigg]\text{,}\label{th1a1}\\
\frac{i+1}{2}=a_{2k}+\frac{1}{a_{2k+1}}\text{,}\label{th1a4}\\
x-A_{2k+1}\geq\bigg[0;b_1,\ldots,b_{2k-1},\frac{j}{2}\bigg]\text{,}\label{th1a3}\\
\frac{j+1}{2}=b_{2k}+\frac{1}{b_{2k+1}}\text{.}\label{th1a5}
\end{gather}
Let us denote by $\frac{p_\ell}{q_\ell}$ and $\frac{r_\ell}{s_ \ell}$ the $\ell$-th convergents of the continued fractions
$$
[0;a_1,\ldots,a_{2k+1},1]\text{ and }[0;b_1,\ldots,b_{2k+1},1],
$$
respectively.
Note that for every $\ell\leq2k+1$ we have $\frac{p_\ell}{q_\ell}=A_\ell$ and $\frac{r_\ell}{s_\ell}=B_\ell$.

Our first goal is to demonstrate that $a_{2k+1}=2$. We proceed by contradiction, assuming that $a_{2k+1}=1$ (recall that $a_{2k+1}\in\{1,2\}$). This assumption together with~\eqref{th1a4} implies $\frac{i+1}{2}\in\mathbb{N}$ and
$$
\frac{i}{2}=\frac{i+1}{2}-\frac{1}{2}=a_{2k}+\frac{1}{a_{2k+1}}-\frac{1}{2}=a_{2k}+\frac{1}{1+\frac{1}{1}}\text{.}
$$
Hence, from \eqref{th1a1} and \eqref{th1a2} we obtain
$$
x-B_{2k-1}\geq[0;a_1,\ldots,a_{2k+1},1]>x-B_{2k+1}\text{,}
$$
which implies that $B_{2k-1}<B_{2k+1}$. But this cannot be true, so $a_{2k+1}=2$, as we set to prove.

Then \eqref{th1a4} gives
$$
\frac{i}{2}=\frac{i+1}{2}-\frac{1}{2}=a_{2k}+\frac{1}{a_{2k+1}}-\frac{1}{2}=a_{2k}+\frac{1}{2}-\frac{1}{2}=a_{2k}\,;
$$
hence
$$
\bigg[0;a_1,\ldots,a_{2k-1},\frac{i}{2}\bigg]=[0;a_1,\ldots,a_{2k-1},a_{2k}]\text{.}
$$
Using this result, the inequalities \eqref{th1a1} and \eqref{th1a2} can be combined as follows:
$$
\frac{p_{2k}}{q_{2k}}+\frac{r_{2k-1}}{s_{2k-1}}\leq x<\frac{p_{2k+2}}{q_{2k+2}}+\frac{r_{2k+1}}{s_{2k+1}}\text{,}
$$
so
$$
\frac{p_{2k+2}}{q_{2k+2}}-\frac{p_{2k}}{q_{2k}}>\frac{r_{2k-1}}{s_{2k-1}}-\frac{r_{2k+1}}{s_{2k+1}}\text{.}
$$
When we use \eqref{dif2}, we get
$$
\frac{1}{q_{2k+2}q_{2k}}>\frac{b_{2k+1}}{s_{2k+1}s_{2k-1}}\text{.}
$$
Hence,
\begin{equation}\label{firstca}
\frac{s_{2k+1}}{q_{2k+2}}>\frac{b_{2k+1}q_{2k}}{s_{2k-1}}\text{.}
\end{equation}
In the next step, we will combine \eqref{th1a3}, \eqref{th1a2} and \eqref{firstca}. This can be done in two different ways, depending on the value of~$b_{2k+1}$ that can be either $2$ or $1$.

\emph{Case (i).} Assume that $b_{2k+1}=2$. Then, by using~\eqref{th1a5}, we have
$$
\frac{j}{2}=\frac{j+1}{2}-\frac{1}{2}=b_{2k}+\frac{1}{b_{2k+1}}-\frac{1}{2}=b_{2k}+\frac{1}{2}-\frac{1}{2}=b_{2k}\,.
$$
Hence
$$
\bigg[0;b_1,\ldots,b_{2k-1},\frac{j}{2}\bigg]=[0;b_1,\ldots,b_{2k-1},b_{2k}]\text{.}
$$
Therefore, the inequalities \eqref{th1a3} and \eqref{th1a2} can be combined as follows:
$$
\frac{p_{2k+1}}{q_{2k+1}}+\frac{r_{2k}}{s_{2k}}\leq x<\frac{p_{2k+2}}{q_{2k+2}}+\frac{r_{2k+1}}{s_{2k+1}}\text{,}
$$
so
$$
\frac{r_{2k+1}}{s_{2k+1}}-\frac{r_{2k}}{s_{2k}}>\frac{p_{2k+1}}{q_{2k+1}}-\frac{p_{2k+2}}{q_{2k+2}}\text{.}
$$
Applying \eqref{dif1}, we get that
$$
\frac{1}{s_{2k+1}s_{2k}}>\frac{1}{q_{2k+1}q_{2k+2}}\text{.}
$$
Now, we combine this with \eqref{firstca} and use the assumption $b_{2k+1}=2$ to get
$$
\frac{q_{2k+1}}{s_{2k}}>\frac{s_{2k+1}}{q_{2k+2}}>\frac{2q_{2k}}{s_{2k-1}}\text{,}
$$
which implies that
\begin{equation}\label{fractein}
\frac{q_{2k+1}}{q_{2k}}>\frac{2s_{2k}}{s_{2k-1}}\text{.}
\end{equation}
Finally we rewrite \eqref{fractein} using \eqref{pomer} and $a_{2k+1}=2$ as
$$
[2;a_{2k},\ldots,a_2,a_1]>2\cdot[b_{2k};b_{2k-1},\ldots,b_2,b_1]\text{.}
$$

\emph{Case (ii).} Assume that $b_{2k+1}=1$. Then \eqref{th1a5} gives
$$
\frac{j}{2}=\frac{j+1}{2}-\frac{1}{2}=b_{2k}+\frac{1}{b_{2k+1}}-\frac{1}{2}=b_{2k}+\frac{1}{1+\frac{1}{1}}\,;
$$
so
$$
\bigg[0;b_1,\ldots,b_{2k-1},\frac{j}{2}\bigg]=[0;b_1,\ldots,b_{2k+1},1]\text{.}
$$
Combining the inequalities \eqref{th1a3} and \eqref{th1a2}, we obtain
$$
\frac{p_{2k+1}}{q_{2k+1}}+\frac{r_{2k+2}}{s_{2k+2}}\leq x<\frac{p_{2k+2}}{q_{2k+2}}+\frac{r_{2k+1}}{s_{2k+1}}\text{,}
$$
so
$$
\frac{r_{2k+1}}{s_{2k+1}}-\frac{r_{2k+2}}{s_{2k+2}}>\frac{p_{2k+1}}{q_{2k+1}}-\frac{p_{2k+2}}{q_{2k+2}}\text{.}
$$
Using \eqref{dif1}, we get
$$
\frac{1}{s_{2k+2}s_{2k+1}}>\frac{1}{q_{2k+2}q_{2k+1}}\text{.}
$$
Now, we combine this with \eqref{firstca} and $b_{2k+1}=1$ to get
$$
\frac{q_{2k+1}}{s_{2k+2}}>\frac{s_{2k+1}}{q_{2k+2}}>\frac{q_{2k}}{s_{2k-1}}\text{,}
$$
which implies that (by using \eqref{jmerz} two times)
\begin{equation*}
\frac{q_{2k+1}}{q_{2k}}>\frac{s_{2k+2}}{s_{2k-1}}=\frac{1\cdot s_{2k+1}+s_{2k}}{s_{2k-1}}
=\frac{1\cdot s_{2k}+s_{2k-1}+s_{2k}}{s_{2k-1}}=\frac{2s_{2k}}{s_{2k-1}}+1\text{,}
\end{equation*}
i.e.,
\begin{equation}\label{fracteinb}
\frac{q_{2k+1}}{q_{2k}}>\frac{2s_{2k}}{s_{2k-1}}+1\text{.}
\end{equation}
Finally, we rewrite \eqref{fracteinb} using \eqref{pomer} and $a_{2k+1}=2$ as
$$
[2;a_{2k},\ldots,a_1]>2\cdot[b_{2k};b_{2k-1},\ldots,b_1]+1\text{.}
$$
\end{proof}

Lemma~\ref{helplemB} with its proof is similar to the previous one. It concerns the case when~\eqref{algorit2} cannot be satisfied in the $(k+1)$th step (cf.\ Observation~\ref{th1obs1}).

\begin{lemma}\label{helplemB}
Let $x\in[1,2)$, $k\in\mathbb{N}$, and $a_1,b_1,\ldots,b_{2k+1},a_{2k+2},a_{2k+3}$ be the partial quotients obtained from Construction~\ref{constr1}. If
\begin{equation}\label{th1b2}
x-A_{2k+3}<[0;b_1,\ldots,b_{2k+1},1]\text{,}
\end{equation}
then $b_{2k+1}=2$. Furthermore, if $a_{2k+3}=2$, then
$$
[2;b_{2k},\ldots,b_2,b_1]>2\cdot[a_{2k+2};a_{2k+1},\ldots,a_2,a_1]\text{,}
$$
and if $a_{2k+3}=1$, then
$$
[2;b_{2k},\ldots,b_1]>2\cdot[a_{2k+2};a_{2k+1},\ldots,a_1]+1\text{.}
$$
\end{lemma}

\begin{proof}
By Construction~\ref{constr1}, there are $i,j\in\mathbb{N}$, $i,j\geq2$ such that
\begin{gather}
x-A_{2k+1}\geq\bigg[0;b_1,\ldots,b_{2k-1},\frac{j}{2}\bigg]\text{,}\label{th1b1}\\
\frac{j+1}{2}=b_{2k}+\frac{1}{b_{2k+1}}\text{,}\label{th1b5}\\
x-B_{2k+1}\geq\bigg[0;a_1,\ldots,a_{2k+1},\frac{i}{2}\bigg]\text{,}\label{th1b3}\\
\frac{i+1}{2}=a_{2k+2}+\frac{1}{a_{2k+3}}\text{.}\label{th1b4}
\end{gather}
Let us denote by $\frac{p_\ell}{q_\ell}$ and $\frac{r_\ell}{s_\ell}$ the $\ell$-th convergents of the continued fractions
$$
[0;a_1,\ldots,a_{2k+3},1]\text{ and }[0;b_1,\ldots,b_{2k+1},1],
$$
respectively.
Note that for every $\ell\leq2k+3$ we have $\frac{p_\ell}{q_\ell}=A_\ell$ and for every $\ell\leq2k+1$ we have $\frac{r_\ell}{s_\ell}=B_\ell$.

At first we demonstrate that $b_{2k+1}=2$. The proof is done by contradiction. Let us assume that $b_{2k+1}=1$. Then \eqref{th1b5} implies $\frac{j+1}{2}\in\mathbb{N}$ and
$$
\frac{j}{2}=\frac{j+1}{2}-\frac{1}{2}=b_{2k}+\frac{1}{b_{2k+1}}-\frac{1}{2}=b_{2k}+\frac{1}{1+\frac{1}{1}}\text{.}
$$
Hence, from \eqref{th1b1} and \eqref{th1b2} we get
$$
x-A_{2k+1}\geq[0;b_1,\ldots,b_{2k+1},1]>x-A_{2k+3}\text{,}
$$
which implies $A_{2k+1}<A_{2k+3}$. This statement is obviously false, so $b_{2k+1}=2$. Then we can use~\eqref{th1b5} to get
$$
\frac{j}{2}=\frac{j+1}{2}-\frac{1}{2}=b_{2k}+\frac{1}{b_{2k+1}}-\frac{1}{2}=b_{2k}+\frac{1}{2}-\frac{1}{2}=b_{2k}\,,
$$
and so
$$
\bigg[0;b_1,\ldots,b_{2k-1},\frac{j}{2}\bigg]=[0;b_1,\ldots,b_{2k-1},b_{2k}]\text{.}
$$
With this result in hand, we can combine the inequalities \eqref{th1b1} and \eqref{th1b2} as follows:
$$
\frac{p_{2k+1}}{q_{2k+1}}+\frac{r_{2k}}{s_{2k}}\leq x<\frac{p_{2k+3}}{q_{2k+3}}+\frac{r_{2k+2}}{s_{2k+2}}\text{,}
$$
so
$$
\frac{r_{2k+2}}{s_{2k+2}}-\frac{r_{2k}}{s_{2k}}>\frac{p_{2k+1}}{q_{2k+1}}-\frac{p_{2k+3}}{q_{2k+3}}\text{.}
$$
Applying \eqref{dif2}, we get that
$$
\frac{1}{s_{2k+2}s_{2k}}>\frac{a_{2k+3}}{q_{2k+3}q_{2k+1}}\text{.}
$$
Hence,
\begin{equation}\label{firstcb}
\frac{q_{2k+3}}{s_{2k+2}}>\frac{a_{2k+3}s_{2k}}{q_{2k+1}}\text{.}
\end{equation}
We shall combine inequalities \eqref{th1b3}, \eqref{th1b2} and \eqref{firstcb}. We distinguish two cases, according to the value of~$a_{2k+3}$.

\emph{Case (i).} Assume that $a_{2k+3}=2$. Then, by \eqref{th1b4}, we have
$$
\frac{i}{2}=\frac{i+1}{2}-\frac{1}{2}=a_{2k+2}+\frac{1}{a_{2k+3}}-\frac{1}{2}=a_{2k+2}
$$
so
$$
\bigg[0;a_1,\ldots,a_{2k+1},\frac{i}{2}\bigg]=[0;a_1,\ldots,a_{2k+1},a_{2k+2}]\text{.}
$$
Therefore, the inequalities \eqref{th1b3} and \eqref{th1b2} can be combined as follows:
$$
\frac{p_{2k+2}}{q_{2k+2}}+\frac{r_{2k+1}}{s_{2k+1}}\leq x<\frac{p_{2k+3}}{q_{2k+3}}+\frac{r_{2k+2}}{s_{2k+2}}\text{,}
$$
so
$$
\frac{p_{2k+3}}{q_{2k+3}}-\frac{p_{2k+2}}{q_{2k+2}}>\frac{r_{2k+1}}{s_{2k+1}}-\frac{r_{2k+2}}{s_{2k+2}}\text{.}
$$
Then we use \eqref{dif1} to get
$$
\frac{1}{q_{2k+3}q_{2k+2}}>\frac{1}{s_{2k+1}s_{2k+2}}\text{.}
$$
We combine this with \eqref{firstcb} and $a_{2k+3}=2$ to get
$$
\frac{s_{2k+1}}{q_{2k+2}}>\frac{q_{2k+3}}{s_{2k+2}}>\frac{2s_{2k}}{q_{2k+1}}\text{,}
$$
which implies that
\begin{equation}\label{fractein2}
\frac{s_{2k+1}}{s_{2k}}>\frac{2q_{2k+2}}{q_{2k+1}}\text{.}
\end{equation}
Finally we rewrite \eqref{fractein2} using \eqref{pomer} and $b_{2k+1}=2$ as
$$
[2;b_{2k},\ldots,b_2,b_1]>2\cdot[a_{2k+2};a_{2k+1},\ldots,a_2,a_1]\text{.}
$$

\emph{Case (ii).} Assume that $a_{2k+3}=1$. By using~\eqref{th1b4}, we get
$$
\frac{i}{2}=\frac{i+1}{2}-\frac{1}{2}=a_{2k+2}+\frac{1}{a_{2k+3}}-\frac{1}{2}=a_{2k+2}+\frac{1}{1+\frac{1}{1}}
$$
so
$$
\bigg[0;a_1,\ldots,a_{2k+1},\frac{i}{2}\bigg]=[0;a_1,\ldots,a_{2k+3},1]\text{.}
$$
Therefore, the inequalities \eqref{th1b3} and \eqref{th1b2} can be combined as follows:
$$
\frac{p_{2k+4}}{q_{2k+4}}+\frac{r_{2k+1}}{s_{2k+1}}\leq x<\frac{p_{2k+3}}{q_{2k+3}}+\frac{r_{2k+2}}{s_{2k+2}}\text{,}
$$
so
$$
\frac{p_{2k+3}}{q_{2k+3}}-\frac{p_{2k+4}}{q_{2k+4}}>\frac{r_{2k+1}}{s_{2k+1}}-\frac{r_{2k+2}}{s_{2k+2}}\text{.}
$$
Using \eqref{dif1}, we get
$$
\frac{1}{q_{2k+3}q_{2k+4}}>\frac{1}{s_{2k+1}s_{2k+2}}\text{.}
$$
We combine this inequality with \eqref{firstcb} and $a_{2k+3}=1$, arriving at
$$
\frac{s_{2k+1}}{q_{2k+4}}>\frac{q_{2k+3}}{s_{2k+2}}>\frac{s_{2k}}{q_{2k+1}}\text{,}
$$
which leads to (by using \eqref{jmerz} two times)
\begin{equation*}
\frac{s_{2k+1}}{s_{2k}}>\frac{q_{2k+4}}{q_{2k+1}}=\frac{1\cdot q_{2k+3}+q_{2k+2}}{q_{2k+1}}
=\frac{1\cdot q_{2k+2}+q_{2k+1}+q_{2k+2}}{q_{2k+1}}=\frac{2q_{2k+2}}{q_{2k+1}}+1\text{,}
\end{equation*}
i.e.,
\begin{equation}\label{fracteinb2}
\frac{s_{2k+1}}{s_{2k}}>\frac{2q_{2k+2}}{q_{2k+1}}+1\text{.}
\end{equation}
In the last step, we rewrite \eqref{fracteinb2} using \eqref{pomer} and $b_{2k+1}=2$ as
$$
[2;b_{2k},\ldots,b_1]>2\cdot[a_{2k+2};a_{2k+1},\ldots,a_1]+1\text{.}
$$
\end{proof}

\begin{lemma}\label{th1obs3}
Let $x\in[1;2)$. Then, for every natural~$k$, the values of $i,j\in\mathbb{N}$, $i,j\geq2$ can be chosen such that the~conditions \eqref{algorit1} and \eqref{algorit2} are satisfied.
\end{lemma}

\begin{proof}
We shall prove the statement by contradiction, utilizing the result of Observation~\ref{th1obs1}. Suppose that $k+1$ is the lowest value for which \eqref{th1alt1} or \eqref{th1alt2} is violated. Then, two cases can happen.

\textbf{Case 1.} Assume that \eqref{algorit1}, \eqref{algorit3} are satisfied for some $i$ in the $k$-th step and \eqref{algorit2}, \eqref{algorit4} are satisfied for some $j$ in the $k$-th step while \eqref{th1alt1} is violated in the $(k+1)$th step.

This altogether means that assumptions of Lemma~\ref{helplemA} are fulfilled. Let us distinguish cases $b_{2k=1}=2$ and $b_{2k+1}=1$. If $b_{2k+1}=2$, Lemma~\ref{helplemA} gives
$$
[2;a_{2k},\ldots,a_2,a_1]>2\cdot[b_{2k};b_{2k-1},\ldots,b_2,b_1]\text{.}
$$
We can estimate both sides (due to $a_{2n-1},b_{2n-1}\in\{1,2\}$ and $a_{2n},b_{2n}\in\mathbb{N}$ for $n\in\mathbb{N}$) as follows:
\begin{equation*}
[2;\overline{1,2}]>[2;a_{2k},\ldots,a_1]
>2\cdot[b_{2k};\ldots,b_1]>2\cdot[1;\overline{2,1}]\text{,}
\end{equation*}
which implies that
$$
1+\sqrt{3}=[2;\overline{1,2}]>2\cdot[1;\overline{2,1}]=1+\sqrt{3}\text{,}
$$
so we get a contradiction.

If $b_{2k+1}=1$, we get, again by Lemma~\ref{helplemA}, that
$$
[2;a_{2k},\ldots,a_1]>2\cdot[b_{2k};b_{2k-1},\ldots,b_1]+1\text{.}
$$
Trivial estimates of both sides give
$$
3>[2;a_{2k},\ldots,a_1]>2\cdot[b_{2k};\ldots,b_1]+1>3\text{,}
$$
which leads to a contradiction ($3>3$) as well. Therefore, the first case cannot happen.

\textbf{Case 2.} Assume that \eqref{algorit2}, \eqref{algorit4} are satisfied for some $j$ in the $k$-th step and \eqref{algorit1}, \eqref{algorit3} are satisfied for some $i$ in the $(k+1)$th step while \eqref{th1alt2} is violated in the $(k+1)$th step.

These assumptions allow us to apply Lemma~\ref{helplemB}. If $a_{2k+3}=2$, we get that
$$
[2;b_{2k},\ldots,b_2,b_1]>2\cdot[a_{2k+2};a_{2k+1},\ldots,a_2,a_1]\text{.}
$$
Estimating both sides (recall that $a_{2n-1},b_{2n-1}\in\{1,2\}$ and $a_{2n},b_{2n}\in\mathbb{N}$ for $n\in\mathbb{N}$), we obtain
\begin{equation*}
[2;\overline{1,2}]>[2;b_{2k},\ldots,b_1]\\
>2\cdot[a_{2k+2};\ldots,a_1]>2\cdot[1;\overline{2,1}]\text{,}
\end{equation*}
which implies
$$
1+\sqrt{3}=[2;\overline{1,2}]>2\cdot[1;\overline{2,1}]=1+\sqrt{3}\text{,}
$$
leading to a contradiction.

If $a_{2k+3}=1$, Lemma~\ref{helplemB} gives
$$
[2;b_{2k},\ldots,b_1]>2\cdot[a_{2k+2};a_{2k+1},\ldots,a_1]+1\text{;}
$$
simple estimates of both sides result in
\begin{equation*}
3>[2;b_{2k},\ldots,b_1]
>2\cdot[a_{2k+2};a_{2k+1},\ldots,a_1]+1>3\text{;}
\end{equation*}
i.e., we have again obtained a contradiction.

To sum up, neither case is possible. The proof by contradiction is thus completed; we have demonstrated that the algorithm runs successfully for every $k\in\mathbb{N}$.
\end{proof}

\begin{proposition}\label{rem2point}
The~sum
$$
[0;a_1,a_2,a_3,\ldots]+[0;b_1,b_2,b_3,\ldots]
$$
with the partial quotients determined by Construction~\ref{constr1} converges to the given $x\in[1,2)$.
\end{proposition}
\begin{proof}
Let $x\in[1,2)$. Lemma~\ref{th1obs3} shows that \eqref{algorit1} is satisfied for some~$i$ in the $k$-th step for every $k\in\mathbb{N}$. I.e., for every $k\in\mathbb{N}$, there is an $i$ such that
\begin{equation*}
	\bigg[0;\ldots,a_{2k-1},\frac{i}{2}\bigg]+B_{2k-1}\leq x
	<\bigg[0;\ldots,a_{2k-1},\frac{i+1}{2}\bigg]+B_{2k-1}\text{.}
\end{equation*}
Hence
\begin{equation*}
\lim_{k\to\infty}\Bigg(\bigg[0;\ldots,a_{2k-1},\frac{i}{2}\bigg]+B_{2k-1}\Bigg)\leq x 
\leq \lim_{k\to\infty}\Bigg(\bigg[0;\ldots,a_{2k-1},\frac{i+1}{2}\bigg]+B_{2k-1}\Bigg)\text{.}
\end{equation*}
That is
\begin{equation*}
[0;a_1,a_2,a_3,\ldots]+[0;b_1,b_2,b_3,\ldots]\leq x 
\leq [0;a_1,a_2,a_3,\ldots]+[0;b_1,b_2,b_3,\ldots]\text{,}
\end{equation*}
and so
$$
x=[0;a_1,a_2,a_3,\ldots]+[0;b_1,b_2,b_3,\ldots]\text{.}
$$
\end{proof}

Proposition~\ref{rem2point} proves that a~representation obtained by the algorithm is equal to the given $x\in[1,2)$. At this moment Theorem~\ref{th1} is proved for any $x\in[1,2)$. The extension of the proof to the other values of $x$ is straightforward, see Observation~\ref{remfin} below.

\begin{observation}\label{remfin}
Let $m\in\mathbb{Z}$. If
$$
[0;a_1,a_2,a_3,\ldots]+[0;b_1,b_2,b_3,\ldots]
$$
is a representation of an $x\in[1,2)$ obtained by Construction~\ref{constr1}, then
$$
[m;a_1,a_2,a_3,\ldots]+[0;b_1,b_2,b_3,\ldots]
$$
is a representation of the number $m+x\in\mathbb{R}$ because
$$
a_0=\lfloor m+x\rfloor -1=\lfloor x\rfloor-1+m=1-1+m=m\text{.}
$$
\end{observation}

Observation~\ref{remfin} implies that Theorem~\ref{th1} is valid for every $x\in\mathbb{R}$. The proof is thus completed.

\section{Conclusions}

Our results contribute to the knowledge on the representability of real numbers by sums and products of continued fractions with restricted values of odd order and even order partial quotients. Most importantly, we have proved that every real number is representable as a~sum of two continued fractions with odd-order partial quotients taking values from the set $\{1,2\}$.

Concerning the sum of \emph{three} continued fractions, we have proved that every real number is representable as a~sum
$$
[0;1,a_2,1,a_4,\ldots]+[0;1,b_2,1,b_4,\ldots]+[c_0;c_1,c_2,\overline{1}]
$$
with $c_1\in\{1,2\}$.

Lastly, concerning the \emph{product} of two continued fractions, we have proved that every positive real number is representable as a~product
$$
[a_0;a_1,a_2,1,a_4,1,a_6,\ldots]\cdot[0;1,b_2,1,b_4,1,b_6,\ldots]
$$
with $a_1\in\mathbb{N}$.

These results naturally serve as a motivation for solving a variety of related problems:
\begin{itemize}
\item Can every real number be written as a~sum of two continued fractions, one with odd-order partial quotients being ones, the~other with even-order partial quotients being ones? (See Remark~\ref{rem}.)
\item Can every positive real number be written as a~product of two continued fractions, one with odd-order partial quotients being ones, the~other with even-order partial quotients being ones?
\item What can be said about representability of real numbers as sums and products of continued fractions with either odd-order or even-order partial quotients being some fixed natural constant~$r>1$?
\item What can be said about the representability of real numbers as sums and products of continued fractions with odd-order (or even-order) partial quotients being bounded from above or from below by a~certain given constant?
\end{itemize}
We estimate the aforementioned problems to be mostly of moderate difficulty and solvable in a manner similar to the approach developed in~\cite{HT2023} and in the present paper.

\clearpage
\appendix
\onecolumn
\end{document}